\documentclass[11pt,letterpaper]{article}
\usepackage[T1]{fontenc}
\usepackage[letterpaper,top=0.90in,bottom=0.95in,left=1.05in,right=1.05in]{geometry}
\usepackage{amsmath,amssymb,amsthm,mathtools}
\usepackage{mathptmx}
\usepackage{caption,titlesec,enumitem,needspace}
\usepackage{booktabs,graphicx,microtype,placeins}
\usepackage[hidelinks]{hyperref}
\usepackage{aliascnt}
\usepackage[nameinlink,capitalize]{cleveref}
\allowdisplaybreaks[2]
\titleformat{\section}{\large\bfseries}{\thesection.}{0.65em}{}
\titleformat{\subsection}{\normalsize\bfseries}{\thesubsection.}{0.55em}{}
\titlespacing*{\section}{0pt}{2.1ex plus .4ex}{1.0ex}
\titlespacing*{\subsection}{0pt}{1.6ex plus .3ex}{.7ex}
\setlist[itemize]{leftmargin=1.6em,itemsep=2pt,topsep=4pt}
\makeatletter
\renewcommand{\maketitle}{%
 \begin{center}
 {\LARGE\bfseries\@title\par}
 \vspace{1.0em}
 {\normalsize\@author\par}
 \end{center}
 \vspace{.35em}}
\renewenvironment{abstract}{\par\small\noindent\textbf{Abstract.}\enspace\ignorespaces}{\par\normalsize\smallskip}
\makeatother
\numberwithin{equation}{section}
\newtheorem{theorem}{Theorem}[section]
\newaliascnt{proposition}{theorem}
\newtheorem{proposition}[proposition]{Proposition}
\aliascntresetthe{proposition}
\crefname{proposition}{Proposition}{Propositions}
\newaliascnt{lemma}{theorem}
\newtheorem{lemma}[lemma]{Lemma}
\aliascntresetthe{lemma}
\crefname{lemma}{Lemma}{Lemmas}
\newaliascnt{corollary}{theorem}
\newtheorem{corollary}[corollary]{Corollary}
\aliascntresetthe{corollary}
\crefname{corollary}{Corollary}{Corollaries}
\newcommand{\R}{\mathbb R}
\newcommand{\e}{\mathrm e}
\newcommand{\dd}{\mathrm d}
\newcommand{\D}{\partial_y}
\let\Wr\relax
\DeclareMathOperator{\Wr}{Wr}
\DeclareMathOperator{\sech}{sech}
\DeclareMathOperator{\ord}{ord}
\newcommand{\doi}[1]{\href{https://doi.org/#1}{\nolinkurl{#1}}}
\newcommand{\AuthorNames}{Yanhui Bi$^{1,2,*}$, Qingyang Li$^{2}$, and Tao Zhang$^{3}$}
\newcommand{\AuthorAffiliations}{$^1$ Center for Mathematical Sciences, Nanchang Hangkong University, Nanchang, China \\
	$^2$ College of Mathematics and Information Science, Nanchang Hangkong University, Nanchang, China \\$^3$ College of Mathematics and Information Science, Henan Normal University, Xinxiang, China}
\newcommand{\AuthorContact}{biyanhui0523@163.com}
\hypersetup{pdftitle={Auxiliary spectral coalescence and reciprocal singularities
for the modified Camassa--Holm equation with self-consistent sources}}
\title{Auxiliary spectral coalescence and reciprocal singularities\\
for the modified Camassa--Holm equation\\
with self-consistent sources}
\author{\AuthorNames\\[4pt]\small\AuthorAffiliations\\[-1pt]\small\AuthorContact}

\date{}

\begin{document}
\maketitle

\begin{abstract}
In the modified Camassa--Holm equation with self-consistent sources, counting poles of the scalar spectral potential cannot tell us whether a singularity goes to spatial infinity or degenerates at a finite point. To go beyond regular solitons, we merge two auxiliary Darboux energies while keeping the source energy distinct. Each resulting coordinate Wronskian vanishes just once (order \(1\) or \(3\)) at a logarithmic end, while an order-\(\ell\) finite-coordinate Jacobian zero produces power-law momentum blow-up of order \(\ell/(\ell+1)\) and optimal one-sided \(C^{1,1/(\ell+1)}\) velocity. We also construct an explicit phase fold at which the source coefficient stays nonzero. At fixed time, hyperbolic solutions have at most \(26\) real Jacobian zeros (with multiplicity), whereas trigonometric ones admit arbitrarily many distinct zeros on a fixed interval with the source energy held fixed. These results provide explicit singular profiles and sharp local regularity estimates that may serve as test cases for future studies of weak-solution continuation.
\end{abstract}

\noindent\textbf{Keywords:} Modified Camassa--Holm equation; Self-consistent sources; Confluent Darboux transformation; Reciprocal transformation; Singular solutions

\medskip
\noindent\textbf{MSC 2020:} 37K40; 35Q51

\section{Introduction}\label{sec:intro}

The reciprocal transformation for the modified Camassa--Holm (mCH) equation makes the momentum \(m=u-u_{xx}\) the reciprocal of a coordinate derivative. A spectral formula can therefore be regular in its independent variable \(y\) even where the momentum diverges as a function of \(x\). A second possibility arises when the reciprocal coordinate is given by the logarithm of a quotient of Wronskians, where a zero of either the numerator or the denominator can send \(x\) to infinity. Deciding which of the two mechanisms is at work requires locating the zeros of the two Wronskians and, at the same time, the critical points of their ratio.

We consider the isospectral mCH equation with self-consistent sources in the normalization
\begin{equation}\label{eq:mch}
\begin{split}
 &m_t+(mB)_x=0,\qquad m=u-u_{xx},\qquad
 B=u^2-u_x^2+S,\qquad S=\sum_{j=1}^{n} a_jb_j,\\
 &a_{j,x}=-\tfrac12a_j+\tfrac12\lambda_j m b_j,\qquad
 b_{j,x}=-\tfrac12\lambda_j m a_j+\tfrac12 b_j .
\end{split}
\end{equation}
Here all fields are real, and the \(\lambda_j\) are nonzero constants with pairwise distinct squares. In the families constructed below, the sources enter the time part of the spectral problem as simple poles at \(\pm\lambda_j\), while contributing \(mS\) to the momentum flux. Throughout our analysis, we work with local spatial eigenfunctions and impose no spectral boundary conditions at the endpoints of the reciprocal branches.

In shallow-water wave theory, the source-free mCH equation arises as a cubic-nonlinear integrable model and belongs to the hierarchy introduced via tri-Hamiltonian duality \cite{olver}. Qiao soon found its Lax pair and cusped traveling waves \cite{qiao}, showing early on that singular profiles play a central role in this model. On a positive constant background, Matsuno constructed smooth multisolitons and found the sharp single-soliton regularity threshold with a \(|x-x_0|^{4/3}\) crest law \cite[Sec.~III.A]{matsuno}, a local scaling that we generalize below. Later, Xia, Zhou, and Qiao mapped mCH to a negative-order Korteweg--de Vries (KdV) equation to build multisolitons \cite{xia}, providing the reciprocal setup that we adapt below. For the sourced system \eqref{eq:mch}, Li, Qu, and Zhang derived the Lax pair, Darboux transformations, and explicit one- and two-soliton solutions with distinct energies \cite[Sec.~4]{liqz}. Their regular, nonconfluent solitons give us both the starting model and a clear baseline for comparing our confluent profiles.

On the spectral side, Crum's Wronskian formula \cite{crum} and Matveev's confluent limit \cite{matveev} replace merging columns by spectral derivatives, giving the exact tool we use to build rank-three solutions. In the KdV and modified KdV hierarchies, such hyperbolic and trigonometric columns produce negatons and positons whose poles were studied by Rasinariu, Sukhatme, and Khare \cite{rasinariu}, motivating our comparison below. Mixed soliton--negaton and soliton--positon solutions with variable sources also appear for sourced KdV \cite{zeng}, sourced Camassa--Holm \cite{huang}, and deformed binary Darboux maps \cite{chvart}. For the mCH equation, however, the physical picture is harder to read because we must invert the coordinate map. Counting poles of the scalar spectral potential tells us neither how many divergences \(m(x,t)\) develops nor how strong they are, and that is the gap we address here.

Recent inverse-scattering studies have examined the long-time behavior and soliton resolution of the source-free mCH equation on a nonzero background \cite{yangtianli}, along with the half-line initial-boundary value problem \cite{karpenko}. Our goal here goes in a different direction: we examine the local spatial geometry of explicit branches without assuming a globally invertible reciprocal map.

Unlike the distinct-energy regular solitons built in \cite{liqz}, what is new in this paper is the reciprocal-coordinate geometry created by merging two auxiliary Darboux energies while keeping the source energy distinct (Theorem~\ref{thm:mixed}). First, we classify every logarithmic end of the resulting Wronskian quotient and establish sharp local regularity laws at finite-coordinate Jacobian zeros of any order \(\ell\), extending the source-free crest scaling of \cite{matsuno} (Section~\ref{sec:geometry}). Second, we construct an explicit phase fold in which a double zero of the reciprocal Jacobian, with a nonzero source coefficient, splits into two simple zeros (Theorem~\ref{thm:fold}). Finally, our fixed-time zero counts show a clear contrast between the two confluent families. Hyperbolic profiles obey a uniform upper bound on their real Jacobian zeros, whereas trigonometric ones can generate arbitrarily many turning points on a fixed interval even with the source energy held fixed (Theorems~\ref{thm:hyper} and \ref{thm:high}).

The rest of the paper is organized as follows. In Section~\ref{sec:construct}, we set up the reciprocal transformation, prove the phase-variation and reconstruction formulas for the sourced system, and take the confluent limit in the auxiliary energies. Section~\ref{sec:geometry} separates principal Wronskian zeros at spatial infinity from finite-coordinate Jacobian zeros, establishing both the classification of logarithmic ends and the sharp one-sided regularity laws. In Section~\ref{sec:count}, we build the active-source phase fold, prove the uniform hyperbolic zero bound alongside the high-frequency trigonometric lower bound, and illustrate both regimes numerically. Finally, Section~\ref{sec:end} summarizes our main geometric findings and lists open problems on weak-solution continuation and sharp zero counts.

\section{Confluent Wronskian solutions with a simple source pole}\label{sec:construct}

In this section, we set up the analytical tools for our singularity study. First, we map \eqref{eq:mch} to a scalar spectral problem via the reciprocal transformation; we then derive a Darboux reconstruction formula with active sources and take the confluent limit in two auxiliary energies.

\subsection{Reciprocal transformation and phase variation}

To convert \eqref{eq:mch} into a scalar spectral problem, we set \(Q=u^2-u_x^2\), so that \(Q_x=2mu_x\) and \(B=Q+S\). On any simply connected region where \(m\ne0\), the conservation law in \eqref{eq:mch} makes the one-form \(\dd y=m\,\dd x-mB\,\dd t\) closed, defining a local reciprocal coordinate \(y\). Introducing \(\tau=t\), \(q=1/(2m)\), and \(w=u_x\), we obtain
\begin{equation}\label{eq:recip}
 x_y=2q,\qquad x_\tau=B,\qquad u_y=2qw,\qquad w_y=2qu-1.
\end{equation}
In particular, \(Q_y=2w\). The second component of the spatial spectral problem obeys
\begin{equation}\label{eq:space}
 Lf=Ef,\qquad L=-\D^2+U,\qquad U=q_y+q^2,\qquad E=\lambda^2/4 .
\end{equation}
Rewriting the two source equations in \(y\), we get \(a_{j,y}=-qa_j+\lambda_jb_j/2\) and \(b_{j,y}=qb_j-\lambda_ja_j/2\), and eliminating \(a_j\) shows that \(b_j\) solves \eqref{eq:space} at \(E_j=\lambda_j^2/4\). Conversely, once \(b_j\) is known, we recover the first component directly from
\begin{equation}\label{eq:firstcomponent}
 a_j=2(qb_j-b_{j,y})/\lambda_j .
\end{equation}

Setting \(V=-2(u+w)\), we deduce from \eqref{eq:recip} that \(V_y-2qV=2\) and \(q_\tau=B_y/2=w+S_y/2\). The corresponding scalar time equation, valid for \(\lambda\ne0\) and \(\lambda^2\ne\lambda_j^2\), reads
\begin{equation}\label{eq:time}
 f_\tau=A f_y-\tfrac12 A_y f,\qquad
 A=\frac{V}{\lambda^2}-\sum_{j=1}^n\frac{\lambda_j b_j^2}{\lambda^2-\lambda_j^2}.
\end{equation}
The compatibility condition of \eqref{eq:space} and \eqref{eq:time} and the third-order identity for \(b_j^2\) read
\[
 U_\tau=AU_y+2(U-E)A_y-\tfrac12 A_{yyy},\qquad
 (b_j^2)_{yyy}=4(U-E_j)(b_j^2)_y+2U_yb_j^2.
\]
Substituting \(A\) and using \(4(E-E_j)=\lambda^2-\lambda_j^2\) cancels the poles at \(\pm\lambda_j\) and yields the potential equations
\begin{equation}\label{eq:nkdv}
 U_\tau=-\tfrac12V_y+\tfrac12\sum_{j=1}^n\lambda_j(b_j^2)_y,\qquad
 V_{yyy}-4UV_y-2U_yV=0 .
\end{equation}
We can also verify \eqref{eq:nkdv} directly from the reciprocal fields: applying \(\D+2q\) to \(q_\tau=w+S_y/2\) via the identities
\[
 (\D+2q)w=-\tfrac12 V_y,\qquad (\D+2q)(a_jb_j)_y=\lambda_j(b_j^2)_y
\]
gives the first equation, while differentiating \(V_y=2qV+2\) twice gives the second. The source-free negative flow and its connection to mCH are discussed in \cite{qiaofan,xia}. Below, we use the spatial problem at \(E=0\) to determine both \(x_y\) and the time-dependent integration term in \(x\).

We start from the constant background
\[
 u=m=k>0,\qquad C=\frac{1}{2k},\qquad U_0=C^2,\qquad V_0=-2k,\qquad v(E)=\frac{V_0}{4E}.
\]
We take \(N\ge n\) real, nontrivial Darboux seeds at pairwise distinct nonzero energies \(E_i\), assigning the first \(n\) seeds to the self-consistent sources and the remaining \(N-n\) seeds to auxiliary parameters. For the active seeds, we introduce independent phases \(z_j\) via
\begin{equation}\label{eq:seeds}
 \begin{gathered}
 0<c_j<C,\qquad E_j=C^2-c_j^2,\qquad \lambda_j=2\sqrt{E_j},\\[2pt]
 \xi_j=c_j\bigl(y+v(E_j)\tau+z_j\bigr),\qquad e_j=\e^{\xi_j},\\[2pt]
 \chi_j=\tfrac12\bigl(e_j+\epsilon_j e_j^{-1}\bigr),\qquad \epsilon_j\in\{1,-1\}.
 \end{gathered}
\end{equation}
All other seeds are independent of \(z=(z_1,\ldots,z_n)\). With \(L_0=-\D^2+C^2\) and \(D_0=\partial_\tau|_z\), every seed satisfies \(L_0\chi_i=E_i\chi_i\) and \(D_0\chi_i=v(E_i)\chi_{i,y}\). Throughout, we apply \(\partial_{z_j}\) and \(D_0\) before evaluating at \(z_j=\alpha_j(\tau)\).

Writing \(\Wr(f_1,\ldots,f_N)=\det(\partial_y^{r-1}f_i)_{r,i=1}^N\) (with seeds as columns and \(\Wr(\varnothing)=1\)), we define
\begin{equation}\label{eq:crum}
 \begin{gathered}
 W_N=\Wr(\chi_1,\ldots,\chi_N),\qquad
 \mathcal D_N h=\frac{\Wr(\chi_1,\ldots,\chi_N,h)}{W_N},\\[4pt]
 T_j=\mathcal D_N e_j,\qquad
 P_j=\prod_{\substack{i=1\\ i\ne j}}^{N}(E_j-E_i),\qquad
 \rho_j=\frac{\epsilon_j}{P_j}.
 \end{gathered}
\end{equation}

\begin{lemma}[Phase variation]\label{lem:phase}
On any open set where \(W_N\ne0\), we have \((\log|W_N|)_{yz_j}=\rho_j T_j^2\). Moreover, if \(L_0 f_0=Ef_0\), \(f_0\) is independent of \(z_j\), and \(E\ne E_j\), then \(f=\mathcal D_N f_0\) satisfies
\begin{equation}\label{eq:phase}
 f_{z_j}=\rho_j T_j\,\frac{\Wr(T_j,f)}{E-E_j}.
\end{equation}
\end{lemma}
\begin{proof}
To isolate the dependence on \(z_j\), we move \(\chi_j\) to the last column of the Crum transformation and denote the preceding \((N-1)\)-step transform by \(\mathcal D_{\widehat j}\). Set \(G=\mathcal D_{\widehat j}\chi_j\), \(K=\mathcal D_{\widehat j}e_j\), and \(\sigma=G_y/G\). A single Darboux step \(D=\D-\sigma_0\) at energy \(E_0\) acts on solutions at energy \(E\) by
\[
 (Dh)_y=-\sigma_0 Dh+(E_0-E)h,\qquad
 \Wr(Dh,D\tilde h)=(E-E_0)\Wr(h,\tilde h).
\]
Applying the second identity recursively to \(\Wr(\chi_j,e_j)=\epsilon_j c_j\), we obtain
\[
 \Wr(G,K)=\epsilon_jc_jP_j,\qquad
 T_j=\frac{\epsilon_jc_jP_j}{G},\qquad
 G_{z_j}=c_j(K-G).
\]
Differentiating \(\sigma\) with respect to \(z_j\) gives \(\sigma_{z_j}=c_j(K/G)_y=\rho_jT_j^2\). Moving \(\chi_j\) to the last column takes \(N-j\) transpositions, so \(W_N=(-1)^{N-j}G\,W_{\widehat j}\), where \(W_{\widehat j}\) keeps the original order of the remaining columns and is independent of \(z_j\); this establishes the first identity.

For the second identity, write \(h=\mathcal D_{\widehat j}f_0\) (independent of \(z_j\)), so that \(f=(\D-\sigma)h\). Differentiating \(T_j=\epsilon_jc_jP_j/G\) gives \(T_{j,y}=-\sigma T_j\), while the one-step identity above gives \(f_y+\sigma f=(E_j-E)h\). Combining these relations yields
\[
 f_{z_j}=-\sigma_{z_j}h=-\rho_jT_j^2 h,\qquad
 \Wr(T_j,f)=T_j(f_y+\sigma f)=(E_j-E)T_j h,
\]
which directly gives \eqref{eq:phase}. Finally, at fixed time the seeds are real analytic in \(y\) and linearly independent at distinct energies, so no intermediate Wronskian vanishes identically; since the Wronskian expressions are analytic wherever \(W_N\ne0\), both identities extend to all of \(\{W_N\ne0\}\) by continuity.
\end{proof}

\subsection{Reconstruction and regular soliton branches}

With the phase-variation formulas of Lemma~\ref{lem:phase} in hand, we can now combine frozen-time Darboux evolution with the active phase derivatives to reconstruct explicit solutions of \eqref{eq:mch}.

\begin{proposition}[Reconstruction]\label{prop:construction}
Let \(\alpha_j,\beta_j\) be smooth real functions of \(\tau\) satisfying
\begin{equation}\label{eq:beta}
 \beta_j^2=-4\alpha_j'\rho_j/\lambda_j.
\end{equation}
With \(z_j=\alpha_j(\tau)\) define
\begin{equation}\label{eq:fields}
 \begin{aligned}
 U&=C^2-2(\log|W_N|)_{yy}, & V&=-2k+4\D D_0\log|W_N|,\\
 \psi&=\mathcal D_N\e^{Cy}, & q&=(\log|\psi|)_y,\qquad w=D_0q,\\
 u&=-V/2-w, & m&=(2q)^{-1},\qquad b_j=\beta_j T_j,\\
 x&=2\log|\psi|+k^2\tau+\gamma, & t&=\tau .
 \end{aligned}
\end{equation}
Here \(\gamma\) is constant and \(a_j\) is given by \eqref{eq:firstcomponent}. On every local inverse branch where \(W_N\psi q\ne0\), the reconstructed fields solve \eqref{eq:mch}.
\end{proposition}
\begin{proof}
We check the spatial, frozen-time, and phase-variation equations in turn. At fixed \(z\), the spatial Crum transformation gives \(\psi_{yy}=U\psi\) and \(T_{j,yy}=(U-E_j)T_j\). For the frozen-time equation, a single step with seed \(G\) at energy \(E_0\) sends \(U,V\) to \(\widetilde U=U-2\sigma_y\) and \(\widetilde V=V+4D_0\sigma\), where \(\sigma=G_y/G\). Using the Riccati equation and \(D_0U=-V_y/2\), we obtain
\[
 4E_0D_0\sigma=(V\sigma-\tfrac12 V_y)_y,\qquad
 (D_0\sigma)_y+2\sigma D_0\sigma=-\tfrac12 V_y.
\]
Setting \(D=\D-\sigma\) and \(\mathcal A=(V\D-\tfrac12 V_y)/(4E)\), we arrive at the intertwining relation
\[
 (D_0D)+D\mathcal A-\widetilde{\mathcal A}D
 =-(D_0\sigma)(\D^2-U+E)/E ,
\]
which proves covariance on spatial solutions at \(E\ne0\). Iterating over all \(N\) steps yields the frozen potentials in \eqref{eq:fields} together with \(D_0U=-V_y/2\). By Lemma~\ref{lem:phase}, \eqref{eq:beta}, and \(b_j=\beta_j T_j\), each active phase contributes
\[
 \alpha_j'\partial_{z_j}U
 =-2\alpha_j'\partial_y^2\partial_{z_j}\log|W_N|
 =-2\alpha_j'\rho_j(T_j^2)_y
 =\frac{\lambda_j}{2}(b_j^2)_y.
\]
Combining this with \(D_0U=-V_y/2\) via \(\partial_\tau=D_0+\sum_{j=1}^n\alpha_j'\partial_{z_j}\) yields \eqref{eq:nkdv}. Likewise, for any \(f=\mathcal D_N f_0\) (where \(f_0\) solves the constant-background Lax pair at \(E\notin\{0,E_1,\ldots,E_n\}\) and is independent of all active phases), Lemma~\ref{lem:phase}, \(E-E_j=(\lambda^2-\lambda_j^2)/4\), and \eqref{eq:beta} give
\[
 \alpha_j'f_{z_j}
 =\frac{\alpha_j'\rho_j}{\beta_j^2}\,\frac{b_j\Wr(b_j,f)}{E-E_j}
 =-\frac{\lambda_j}{\lambda^2-\lambda_j^2}\Bigl(b_j^2 f_y-\tfrac12(b_j^2)_y f\Bigr),
\]
recovering \eqref{eq:time}.

It remains to fix the physical coordinate in frozen time by propagating the two background identities
\begin{equation}\label{eq:frozen}
 V_y-2qV=2,\qquad Q=V^2/4+Vw=k^2+2D_0\log|\psi|.
\end{equation}
To verify one Darboux step, we set \(h=q-\sigma\), so \(\widetilde\psi=h\psi\). From the two Riccati equations and the first identity in \eqref{eq:frozen}, we have
\[
 h_y=E_0-(q+\sigma)h,\qquad 4E_0D_0\sigma=-(Vh)_y,\qquad
 (Vh)_y=E_0V+h(hV+2),
\]
which yield
\[
 \widetilde q=-\sigma+E_0/h,\qquad
 \widetilde V=-h(hV+2)/E_0 .
\]
Differentiating \(\widetilde V\) and using \(h_y+2\sigma h-2E_0=-E_0-h^2\) confirms \(\widetilde V_y-2\widetilde q\widetilde V=2\). For the second identity in \eqref{eq:frozen}, we use \(w=D_0h+D_0\sigma\) and \(\widetilde w=-D_0\sigma-E_0D_0h/h^2\). Since
\[
 \widetilde V-V=4D_0\sigma,\qquad
 V+\frac{E_0\widetilde V}{h^2}=-\frac{2}{h},
\]
all \(D_0\sigma\) terms cancel and we obtain
\[
 \begin{aligned}
 \widetilde Q-Q
 &=\tfrac14(\widetilde V^2-V^2)+\widetilde V\widetilde w-Vw \\
 &=(\widetilde V+V)D_0\sigma-\widetilde V\Bigl(D_0\sigma+\frac{E_0}{h^2}D_0h\Bigr)-V(D_0h+D_0\sigma) \\
 &=-\Bigl(V+\frac{E_0\widetilde V}{h^2}\Bigr)D_0h
  =\frac{2D_0h}{h}=2D_0\log|h|.
 \end{aligned}
\]
In this way, we see that both identities in \eqref{eq:frozen} propagate step by step from the constant background, and telescoping over all \(N\) steps yields the general case. Because the seeds are analytic at pairwise distinct nonzero energies, all intermediate Wronskians and Darboux factors are nonzero on a dense open subset, where the step-by-step identities hold. Since the final reconstructed expressions are analytic on \(\{W_N\psi\ne0\}\), both identities extend to every component of \(\{W_N\psi\ne0\}\) by continuity.

Finally, applying \eqref{eq:phase} to the \(z\)-independent seed \(\e^{Cy}\) at \(E=0\) gives the source flux
\begin{equation}\label{eq:flux}
 2\alpha_j'\partial_{z_j}\log|\psi|
 =\frac{2\beta_j^2}{\lambda_j}(qT_j^2-T_jT_{j,y})=a_jb_j.
\end{equation}
Combining \eqref{eq:frozen} and \eqref{eq:flux} yields \(x_\tau=Q+S\) and \(x_y=2q\). Differentiating \(U=q_y+q^2\) in frozen time gives \(w_y+2qw=-V_y/2\), so \(u_y=2qw\) and \(w_y=2qu-1\). On any monotone branch, we get \(u_x=w\) and \(u_{xx}=u-m\), while \(m_\tau=-m^2B_y\) becomes \(m_t+(mB)_x=0\) in \((x,t)\). For the two source equations, \eqref{eq:firstcomponent} directly gives \(b_{j,y}-qb_j=-\frac{\lambda_j}{2}a_j\), and using \(U=q_y+q^2\) and \(E_j=\lambda_j^2/4\) yields
\[
\begin{aligned}
 a_{j,y}+qa_j
 &=\frac{2}{\lambda_j}
 \left[(q_y+q^2)b_j-b_{j,yy}\right]\\
 &=-\frac{2}{\lambda_j}(U-E_j)b_j
   +\frac{2}{\lambda_j}(q_y+q^2)b_j\\
 &=\frac{\lambda_j}{2}b_j.
\end{aligned}
\]
\end{proof}

Ordinary solitons provide a useful consistency check for the normalization of the coordinate. Taking \(N=n\), \(0<c_1<\cdots<c_n<C\), \(\epsilon_j=(-1)^{j-1}\), and \(p_j=2c_j\), we have \(E_1>\cdots>E_n>0\) and hence \(\operatorname{sgn}P_j=(-1)^{j-1}\), which gives \(\rho_j=1/|P_j|>0\); thus \(\alpha_j'=-\varphi_j^2\) and \(\beta_j=2\varphi_j/\sqrt{\lambda_j|P_j|}\) satisfy \eqref{eq:beta} for any smooth real \(\varphi_j\).

\begin{corollary}[Regular soliton branches]\label{cor:ordinary}
If \(\sum_j p_j<1/(2k)\), then, at each time, \(y\mapsto x\) is an increasing diffeomorphism of \(\R\) onto \(\R\) (this condition is sufficient for general \(n\) and is not asserted to be necessary). The solution tends to \(u=m=k\), \(a_j=b_j=0\) at each spatial end. For a single soliton with \(0<kp<1\), global spatial regularity holds exactly when \(kp<\sqrt{3}/2\).
\end{corollary}
\begin{proof}
To show that \(W_n\) and \(H_n\) stay strictly positive, we expand \(W_n\) by selecting one exponential \(\e^{\eta_j\xi_j}\) (\(\eta_j=\pm1\)) from each column. The sign of the resulting Vandermonde determinant at \(\eta_j c_j\) is \(\prod_{j=1}^n\eta_j^{j-1}\), which cancels the alternating signs \(\epsilon_j=(-1)^{j-1}\) in the seeds and leaves every coefficient strictly positive. Expanding \(H_n=\Wr(\chi_1,\ldots,\chi_n,\e^{Cy})\) in the same way multiplies each term by the positive factor
\[
 \e^{Cy}\prod_{j=1}^n(C-\eta_jc_j)>0,
\]
so both \(W_n\) and \(H_n\) are positive sums of exponentials. Because the logarithmic derivative of either sum is a convex combination of its exponential rates, taking their difference yields
\[
 q=\bigl(\log|H_n/W_n|\bigr)_y \ge C-2\sum_{j=1}^n c_j > 0.
\]
Reading off the dominant terms (all \(\eta_j=1\) as \(y\to+\infty\) and all \(\eta_j=-1\) as \(y\to-\infty\)), we obtain
\[
 \frac{H_n}{W_n}\sim \e^{Cy}\prod_{j=1}^n(C\mp c_j)\qquad (y\to\pm\infty).
\]
Differentiating these asymptotics yields \(V\to-2k\), \(w\to0\), and \(q\to C\), while the deleted-Wronskian formula for \(T_j\) in the proof of Lemma~\ref{lem:phase} gives \(T_j,T_{j,y}=O(\e^{-c_j|y|})\), confirming the source limits.

For the single-soliton threshold (\(n=1\)), we set \(r=kp\) and \(T=\tanh\xi\), which directly gives \(\psi=C\e^{Cy}(1-rT)\) and
\[
 q=\frac{(rT-\tfrac12)^2+\tfrac34-r^2}{2k(1-rT)} .
\]
As \(T\) increases from \(-1\) to \(1\), \(q\) develops one double zero at \(r=\sqrt3/2\) and two simple zeros for \(\sqrt3/2<r<1\). Letting \(\psi^{(0)}\) and \(x^{(0)}\) denote the zero-phase zero mode and coordinate with the same \(\gamma\), we have
\[
 \begin{aligned}
 \psi(y,\tau)&=\e^{-C\alpha(\tau)}\psi^{(0)}\bigl(y+\alpha(\tau),\tau\bigr),\\
 x(y,\tau)&=x^{(0)}\bigl(y+\alpha(\tau),\tau\bigr)-2C\alpha(\tau)
 =x^{(0)}\bigl(y+\alpha(\tau),\tau\bigr)-\frac{\alpha(\tau)}{k}.
 \end{aligned}
\]
On corresponding inverse branches, the reconstructed velocity therefore satisfies \(u(x,t)=u^{(0)}(x+\alpha(t)/k,t)\), where \(u^{(0)}\) is the zero-phase, source-free field. This recovers Matsuno's source-free threshold \cite[Eqs.~(3.5)--(3.6)]{matsuno}.
\end{proof}

\subsection{The auxiliary confluent limit}

We now pass from distinct-energy solitons to a confluent construction in which two auxiliary energies merge while the source energy remains distinct. We keep one active seed \(\chi=\cosh\xi_*\), where
\[
 0<\nu<C,\qquad E_*=C^2-\nu^2,\qquad
 \lambda_*=2\sqrt{E_*},\qquad
 \xi_*=\nu(y+v(E_*)\tau+z).
\]
For an auxiliary parameter \(\zeta=2c>0\), we choose one of the two families
\begin{equation}\label{eq:families}
\begin{gathered}
 \begin{array}{@{}lccc@{}}
  \toprule
  \text{Family} & g(\zeta) & E_{\rm a} & \text{Admissible range}\\
  \midrule
  \text{Hyperbolic (\(\epsilon=+1\))} & \cosh\theta & C^2-c^2 & 0<c<C,\; c\ne\nu\\
  \text{Trigonometric (\(\epsilon=-1\))} & \sin\theta & C^2+c^2 & c>0\\
  \bottomrule
 \end{array}\\[3pt]
 \theta = c\bigl(y+v(E_{\rm a})\tau+\delta(\zeta)\bigr),
\end{gathered}
\end{equation}
where the phase \(\delta\) is real and \(C^1\) near the chosen \(\zeta\). With \(E_{\rm a}=C^2-\epsilon c^2\) and \(E_{\rm a}'=\partial_\zeta E_{\rm a}=-\epsilon c\), the two auxiliary columns \(g,g_\zeta\) satisfy
\[
 (L_0-E_{\rm a})g=0,\qquad (L_0-E_{\rm a})g_\zeta=E_{\rm a}'g .
\]
In other words, \(g_\zeta/E_{\rm a}'\) forms the second member of a length-two Jordan chain for \(L_0\). Differentiating the frozen-time relation \(D_0 g=v(E_{\rm a})g_y\) with respect to \(\zeta\) likewise gives \(D_0 g_\zeta=v(E_{\rm a})g_{\zeta,y}+E_{\rm a}'v'(E_{\rm a})g_y\), so the confluent column inherits the frozen-time evolution, and we only need \(\delta\) to be \(C^1\) in \(\zeta\) for the limit to hold.

The three determinants that enter the solution are
\begin{equation}\label{eq:WHF}
 W=\Wr(\chi,g,g_\zeta),\qquad
 H=\Wr(\chi,g,g_\zeta,\e^{Cy}),\qquad
 F=\Wr(\chi,g,g_\zeta,\e^{\xi_*}).
\end{equation}
We set \(\Delta=WH_y-W_yH\) and \(P=(E_*-E_{\rm a})^2\), and choose a smooth function \(\alpha(\tau)\) with \(\alpha'<0\).

\begin{theorem}[Mixed solutions with one source]\label{thm:mixed}
For either family in \eqref{eq:families}, set \(z=\alpha(\tau)\) after differentiation. In \eqref{eq:fields} take
\begin{equation}\label{eq:mixedfields}
 W_N=W,\qquad \psi=H/W,\qquad q=\Delta/(WH),\qquad
 b=\sqrt{\frac{-4\alpha'}{\lambda_*P}}\,\frac{F}{W}.
\end{equation}
On \(\Omega=\{WH\Delta\ne0\}\), these formulas and \eqref{eq:firstcomponent} give smooth real solutions of the single-source equation on every local inverse branch. The coefficient \(S=ab\) is nontrivial on every open spatial branch, and the time equation \eqref{eq:time} has simple source poles at \(\pm\lambda_*\) with nonzero residues for generic \(y\).
\end{theorem}
\begin{proof}
To pass to the confluent limit, we take \(g(\zeta)\) and \(g(\zeta+h)\) (\(h\ne0\) small) as the two auxiliary seeds in Proposition~\ref{prop:construction}. Subtracting the first auxiliary column from the second and dividing by \(h\) multiplies all three Wronskians by the same \((y,\tau,z)\)-independent constant \(1/h\), leaving every ratio and logarithmic derivative unchanged. Because \(\delta\) is \(C^1\) in \(\zeta\), the normalized determinants and all finite-order derivatives in \((y,\tau,z)\) converge locally uniformly to \(W,H,F\) as \(h\to0\), while the spectral product for the active seed tends to \(P>0\). On compact subsets of \(\Omega\), the reconstructed fields \((x,u,m,a,b)\) and their required derivatives converge uniformly, so both \eqref{eq:mch} and the time equation \eqref{eq:time} pass to the limit.

In the limiting time operator \(\mathcal T(\lambda)=A\D-\tfrac12 A_y\), the source term is proportional to \(b^2/(\lambda^2-\lambda_*^2)\), giving simple poles at \(\lambda=\pm\lambda_*\) with explicit residues
\[
 \operatorname*{Res}_{\lambda=\pm\lambda_*}\mathcal T(\lambda)
 =\mp\frac{b^2}{2}\D\pm\frac{(b^2)_y}{4}.
\]
To verify that the source remains active and these residues are nonzero for generic \(y\), we move the active seed \(\chi\) to the last column of \(F\) (two transpositions) and apply the deleted-Wronskian formula for \(T_j\) from Lemma~\ref{lem:phase} in the limit \(h\to0\):
\begin{equation}\label{eq:Fminor}
 F=\nu P\Wr(g,g_\zeta),\qquad F_y=-\nu P E_{\rm a}'g^2 .
\end{equation}
Since the integral of \(g^2\) over every nonempty interval is strictly positive, we see that \(F\) is strictly monotone at each fixed time, so \(b\) cannot vanish identically on any open subinterval of \(\Omega\). If \(S=ab\) vanished on an open subinterval, then \(a\) would vanish where \(b\ne0\), contradicting \(a_y+qa=\lambda_*b/2\). This shows that \(S\not\equiv0\) on every open spatial branch, so the residues at \(\pm\lambda_*\) are nonzero for generic \(y\).
\end{proof}

In the following sections, we focus on these two confluent one-source families. At a fixed time, the spatial profile \(q\) depends only on \(\alpha(\tau)\), whereas the time derivative \(\alpha'(\tau)\) scales \(b^2\) and enters the flux \(x_\tau=u^2-w^2+ab\); this distinction will be important in Section~\ref{sec:count} when we interpret the phase bifurcation.

\section{Geometry of the reciprocal coordinate}\label{sec:geometry}

Having constructed the hyperbolic and trigonometric confluent solutions in Section~\ref{sec:construct}, we now examine how their reciprocal coordinate behaves in physical space. We first classify the zeros of the principal Wronskians \(W\) and \(H\), and then turn to the finite-coordinate zeros of the Jacobian.

\subsection{Wronskian zeros and logarithmic ends}

At a fixed time, we factor the spatial Darboux transformation into two regular steps using \(\chi>0\) and the transformed zero mode. Their logarithmic derivatives are
\begin{equation}\label{eq:factorsteps}
 \sigma=\nu\tanh\xi_*,\qquad
 \vartheta=C-\frac{\sigma_y}{C-\sigma},\qquad
 \Wr(\chi,\e^{Cy})=\chi\,\e^{Cy}(C-\sigma)>0 .
\end{equation}
We see right away that both Darboux steps remain regular on the whole real line. Setting
\[
 h=(\D-\sigma)g,\qquad \widehat h=(\D-\vartheta)h,\qquad
 Y=\Wr(h,h_\zeta),\qquad Z=\Wr(\widehat h,\widehat h_\zeta),
\]
we apply the Jacobi identity for Wronskians to obtain \(W=\chi Y\) and \(H=\Wr(\chi,\e^{Cy})Z\), since the zero-mode column crosses two auxiliary columns. Because \(\sigma\) and \(\vartheta\) in \eqref{eq:factorsteps} depend only on the active seed and the constant background, they are independent of \(\zeta\); differentiating the spatial equation at \(E_{\rm a}\) yields
\begin{equation}\label{eq:kernels}
 Y_y=-E_{\rm a}'h^2,\qquad Z_y=-E_{\rm a}'\widehat h^2,\qquad
 \frac{H}{W}=\e^{Cy}(C-\sigma)\frac{Z}{Y},\qquad
 q=\vartheta+\frac{Z_y}{Z}-\frac{Y_y}{Y}.
\end{equation}
The square-integral relation for a single confluent step is familiar from confluent factorization \cite{fernandez}. In the present situation it controls two different Wronskians, and it is the quotient of these two that determines the physical coordinate. Because \(W\) and \(H\) each carry a strictly monotone factor, each determinant vanishes only once on \(\R\); we next classify their possible zero orders and the resulting behavior of \(x\).

\begin{theorem}[Zeros over spatial infinity]\label{thm:ends}
At each time, \(W\) and \(H\) each have exactly one real zero, simple or triple, and \(q\to C\) as \(y\to\pm\infty\). At a zero \(y_0\) of \(WH\), let \(r_W=\ord_{y_0}W\) and \(r_H=\ord_{y_0}H\), setting the order to zero for a nonvanishing function. The only possible pairs are
\[
 (r_W,r_H)\in\{(1,0),(0,1),(3,1),(1,3)\}.
\]
With \(d_0=r_H-r_W\) and \(z_0=y-y_0\), we have
\begin{equation}\label{eq:ends}
 q=\frac{d_0}{z_0}+O(z_0),\qquad
 m\sim\frac{z_0}{2d_0},\qquad x=2d_0\log|z_0|+O(1).
\end{equation}
In particular, \(d_0>0\) sends \(x\to-\infty\), and \(d_0<0\) sends \(x\to+\infty\).
\end{theorem}
\begin{proof}
We first determine the tail asymptotics as \(y\to\pm\infty\), where \(\sigma\to\pm\nu\) and \(\vartheta\to C\) with exponentially small errors. For the hyperbolic family \(g=\cosh(cy+\theta_0)\), we obtain
\[
 \begin{array}{@{}lcc@{}}
  \toprule
  & y\to+\infty & y\to-\infty \\
  \midrule
  h & \displaystyle\sim \frac{c-\nu}{2}\e^{cy+\theta_0} & \displaystyle\sim \frac{\nu-c}{2}\e^{-cy-\theta_0} \\[6pt]
  \widehat h/h & \longrightarrow c-C & \longrightarrow -c-C \\
  \bottomrule
 \end{array}
\]
Since none of these leading coefficients vanish, we find that both \(h^2\) and \(\widehat h^2\) have divergent integrals on each half-line. Integrating \eqref{eq:kernels} then gives \(Y_y/Y,Z_y/Z\to\pm2c\) at the respective ends, so \(q\to C\).

For the trigonometric family \(g=\sin(cy+\theta_0)\), the leading term in \(h\) is \(c\cos(cy+\theta_0)\mp\nu\sin(cy+\theta_0)\) as \(y\to\pm\infty\), and applying \(\D-C\) yields the leading term in \(\widehat h\) up to an exponentially decaying error. Their respective mean squares are \(M=(c^2+\nu^2)/2\) and \((c^2+C^2)M\). Integrating these mean squares gives
\[
 Y=-E_{\rm a}' M y+O(1),\qquad Z=-E_{\rm a}'(c^2+C^2)M y+O(1),
\]
so both logarithmic derivatives are \(O(|y|^{-1})\), and again \(q\to C\).

Next, we locate the real zeros of \(W\) and \(H\) and determine their orders. In both families, \(Y\) and \(Z\) are strictly monotone and take opposite signs at \(\pm\infty\), so each has a unique real zero. At \(Y(y_0)=0\), the zero is simple if \(h(y_0)\ne0\). If \(h(y_0)=0\), uniqueness for the spatial ODE \((-\D^2+U_1)h=E_{\rm a}h\) (where \(U_1=C^2-2\sigma_y\) is smooth on \(\R\)) forces \(h_y(y_0)\ne0\), while \(h_{yy}=(U_1-E_{\rm a})h\) vanishes at \(y_0\); integrating \(h^2\) then yields \(Y=-E_{\rm a}'h_y(y_0)^2 z_0^3/3+O(z_0^5)\). The same argument with \(h\) replaced by \(\widehat h\) gives \(r_H\in\{1,3\}\), and the nonvanishing prefactors in \eqref{eq:factorsteps} transfer these orders directly to \(W\) and \(H\).

It remains to classify the case where \(W\) and \(H\) share a zero. Factoring \(W=z_0^{r_W} W_{\rm reg}\) (\(W_{\rm reg}(y_0)\ne0\)), we find \(U=2r_W/z_0^2+U_{\rm reg}\) with \(U_{\rm reg}\) analytic (so \(U\) has no \(z_0^{-1}\) term). Writing \(H/W=z_0^{d_0}(A_0+A_1 z_0+\cdots)\) with \(A_0\ne0\) and substituting into \((H/W)_{yy}=U(H/W)\), we match coefficients at orders \(z_0^{d_0-2}\) and \(z_0^{d_0-1}\) (before \(U_{\rm reg}A_0\) enters at order \(z_0^{d_0}\)):
\[
 d_0(d_0-1)=2r_W,\qquad \bigl[d_0(d_0+1)-2r_W\bigr]A_1=2d_0 A_1=0.
\]
Intersecting \(d_0(d_0-1)=2r_W\) with \(r_W,r_H\in\{0,1,3\}\) and \(r_W+r_H>0\) leaves precisely the four listed pairs, all with \(d_0\ne0\). We therefore get \(A_1=0\), so the constant term in \((\log|H/W|)_y\) vanishes and \eqref{eq:ends} follows by integrating \(x_y=2q\).
\end{proof}

We call a real zero \(y_0\) of \(WH\) a \emph{logarithmic end} of the reciprocal coordinate, since \eqref{eq:ends} gives \(x=2d_0\log|y-y_0|+O(1)\) with \(d_0\ne0\) and therefore sends \(y\to y_0\) to spatial infinity. In particular, a triple zero of either Wronskian must coincide with a simple zero of the other; the four admissible cases are summarized in Table~\ref{tab:ends}.

\begin{table}[!htbp]
\centering
\caption{Orders of the coordinate Wronskians and the associated logarithmic ends, with \(z_0=y-y_0\).}
\label{tab:ends}
\small
\begin{tabular}{@{}ccll@{}}
\toprule
\(r_W\) & \(r_H\) & Leading term of \(x\) & Limit of \(x\) \\
\midrule
1 & 0 & \(-2\log|z_0|\) & \(+\infty\) \\
0 & 1 & \(2\log|z_0|\) & \(-\infty\) \\
3 & 1 & \(-4\log|z_0|\) & \(+\infty\) \\
1 & 3 & \(4\log|z_0|\) & \(-\infty\) \\
\bottomrule
\end{tabular}
\end{table}

The same indicial equation describes the source fields at a logarithmic end. Setting \(e_0=\ord_{y_0}F-r_W\), we observe that \(F/W\) solves the spatial equation at \(E_*\), so \(e_0(e_0-1)=2r_W\). If \(b\sim b_0z_0^{e_0}\) with \(b_0\ne0\), then
\[
 a\sim
 \begin{cases}
 2(d_0-e_0)b_0z_0^{e_0-1}/\lambda_*,&d_0\ne e_0,\\[2pt]
 \lambda_* b_0z_0^{e_0+1}/[2(2e_0+1)],&d_0=e_0 .
 \end{cases}
\]
We obtain the first line directly from \eqref{eq:firstcomponent}. In the second case, the same coefficient comparison as for \(H/W\) kills the next Laurent term of \(b\), so we get \(a=O(z_0^{e_0+1})\) and determine its leading coefficient from \(a_y+qa=\lambda_* b/2\).

\subsection{Finite-coordinate singularities and sharp regularity}

Away from \(WH=0\), all fields \(x,q,u,w,a,b\) are analytic in \(y\) at fixed time, and a zero of \(x_y\) produces a very different kind of singularity. The same local calculation applies to the one-soliton formula at and above the threshold in Corollary~\ref{cor:ordinary}.

\begin{theorem}[Sharp regularity on an inverse branch]\label{thm:finite}
Let \(W(y_0)H(y_0)\ne0\) and \(q(y)=c_0(y-y_0)^\ell+O((y-y_0)^{\ell+1})\), with \(\ell\ge1\) and \(c_0\ne0\). Set \(x_0=x(y_0,\tau)\), \(w_0=w(y_0,\tau)\), and \(\gamma_\ell=1/(\ell+1)\). On each adjacent monotone branch,
\begin{equation}\label{eq:power}
 \begin{split}
 |m(x)|&\sim
 \frac{|x-x_0|^{-\ell/(\ell+1)}}
 {(2|c_0|)^{1/(\ell+1)}(\ell+1)^{\ell/(\ell+1)}},\\
 |u_x(x)-w_0|&\sim
 \left(\frac{\ell+1}{2|c_0|}\right)^{1/(\ell+1)} |x-x_0|^{1/(\ell+1)} .
 \end{split}
\end{equation}
The one-sided extension of \(u\) belongs to \(C^{1,\gamma_\ell}\) with optimal exponent \(\gamma_\ell\), and \(u_{xx}\sim-m\). For any sufficiently short one-sided interval \(J\) ending at \(x_0\) and \(1\le p<\infty\),
\begin{equation}\label{eq:sobolev}
 m\in L^p(J)\quad\Longleftrightarrow\quad u\in W^{2,p}(J)
 \quad\Longleftrightarrow\quad p<1+\frac1\ell .
\end{equation}
For odd \(\ell\), the map \(y\mapsto x\) turns at \(y_0\); for even \(\ell\), it stays strictly monotone there with unbounded inverse slope. These regularity statements are branchwise and, for odd \(\ell\), do not assert a single-valued continuation across the turning point.
\end{theorem}
\begin{proof}
To derive \eqref{eq:power} and the parity statement, we set \(z_0=y-y_0\). Integrating \(x_y=2q\) and evaluating \(w_y=2qu-1\) at \(y_0\) (where \(w_y(y_0)=-1\)) give
\[
 x-x_0=\frac{2c_0}{\ell+1}z_0^{\ell+1}+O(z_0^{\ell+2}),\qquad
 w-w_0=-z_0+O(z_0^2).
\]
Inverting the first relation on each one-sided branch yields the parity claim and the first asymptotic in \eqref{eq:power}. Since \(w=u_x\) on the inverse branch, substituting \(z_0\) in terms of \(x-x_0\) into the second relation proves the second asymptotic in \eqref{eq:power} with its nonzero prefactor; because \(u\) remains bounded near \(y_0\), we also get \(u_{xx}=u-m\sim-m\).

Next, to establish the Sobolev threshold \eqref{eq:sobolev}, we use \(|\dd x|=2|q|\,|\dd y|\) and \(|m|=1/(2|q|)\) to write
\[
 \int_J |m(x)|^p\,\dd x = 2^{1-p}\int_{J_y}|q(y)|^{1-p}\,\dd y,
\]
whose convergence near \(y_0\) reduces to that of \(\int_0^\delta s^{-\ell(p-1)}\,\dd s\). This integral is finite if and only if \(p<1+1/\ell\) (with a logarithmic divergence at equality). Because \(u\) and \(u_x\) both extend continuously to \(x_0\) and \(u_{xx}=u-m\), this proves \eqref{eq:sobolev}.

Finally, to verify the optimal H\"older exponent, we note that on a one-sided interval the integral of \(|x-x_0|^{\gamma_\ell-1}\) between \(x_1\) and \(x_2\) is at most \(|x_2-x_1|^{\gamma_\ell}/\gamma_\ell\). Integrating the bound on \(u_{xx}\) yields the full \(C^{1,\gamma_\ell}\) estimate, while the nonzero leading coefficient for \(u_x-w_0\) in \eqref{eq:power} rules out any larger exponent.
\end{proof}

For \(\ell=1\), the momentum exponent is \(1/2\) and the velocity belongs to \(C^{1,1/2}\); for \(\ell=2\), they are \(2/3\) and \(C^{1,1/3}\), respectively. We realize both multiplicities explicitly in Section~\ref{sec:count}, while the statement for higher \(\ell\) is conditional on the existence of a zero of that order.

\section{Phase bifurcation and Jacobian zero counts}\label{sec:count}

The regularity laws of Section~\ref{sec:geometry} apply to any finite-coordinate zero of \(x_y\), so it is natural to ask how such zeros are created and how many of them can appear at a fixed time. In this section, we first construct an explicit phase fold that realizes both \(\ell=2\) and \(\ell=1\) with a nonzero source, and then contrast the global zero counts of our hyperbolic and trigonometric families.

\subsection{An explicit phase fold}

We fix \(\tau=0\), \(\alpha(0)=0\), and \(\zeta_0=2c\). Even when a phase shift holds \(g(\zeta_0)\) fixed, its spectral derivative still deforms the confluent column \(g_\zeta(\zeta_0)\). Specifically, we choose
\begin{equation}\label{eq:centered}
 \delta(\zeta;d)=
 \begin{cases}
  2d(\zeta-\zeta_0)/\zeta_0,&\epsilon=1,\\
  \pi/\zeta+2d(\zeta-\zeta_0)/\zeta_0,&\epsilon=-1 .
 \end{cases}
\end{equation}
With this choice, we obtain \(g=\cosh(cy)\) or \(\cos(cy)\), respectively, together with \(g_\zeta=(y/2+d)g_y/c\) at \(\zeta_0\). The parameter \(d\) changes the spectral derivative of the auxiliary phase while leaving both the source energy and the source phase fixed.

\begin{theorem}[Phase fold]\label{thm:fold}
Set \(\nu^2=C^2/2\), \(D_{\rm a}=E_{\rm a}-E_*\ne0\), and \(d_c=-2D_{\rm a}/(CE_{\rm a})\). For both signs of \(\epsilon\), we have \(WH\ne0\) at \((y,d)=(0,d_c)\) together with
\begin{equation}\label{eq:critical}
 q=q_y=0,\qquad q_{yy}=2CE_{\rm a}>0,\qquad
 q_d=-\frac{C^2E_{\rm a}}{4D_{\rm a}}\ne0 .
\end{equation}
In a sufficiently small neighborhood of \(y=0\) (for \(d\) close enough to \(d_c\)), the Jacobian has no real zero when \(D_{\rm a}(d-d_c)<0\), a single double zero at \(d=d_c\), and two simple zeros when \(D_{\rm a}(d-d_c)>0\), located at
\begin{equation}\label{eq:split}
 y_\pm=\pm\sqrt{\frac{C(d-d_c)}{4D_{\rm a}}}+O(|d-d_c|).
\end{equation}
At the critical point, the source coefficient satisfies \(S_0=(ab)(0,d_c)=-2b(0,d_c)^2/(\lambda_*d_c)\ne0\), where \(b(0,d_c)\) is the value of \(b\) in \eqref{eq:mixedfields} at \(\tau=0\), \(y=0\), and \(d=d_c\). Along either adjacent inverse branch,
\begin{equation}\label{eq:fluxpower}
 |m(x)S(x)|\sim |S_0|(18CE_{\rm a})^{-1/3}|x-x_0|^{-2/3}.
\end{equation}
\end{theorem}
\begin{proof}
To evaluate \(W\), \(H\), and \(q\) explicitly at \(y=0\), we introduce \(Y_0=\Wr(g,g_\zeta)\). For any regular Darboux step \(D=\D-\sigma_0\) at a \(\zeta\)-independent energy \(E_0\), we verify directly from \((Dg_\zeta)_y=-\sigma_0Dg_\zeta+(E_0-E_{\rm a})g_\zeta-E_{\rm a}'g\) that
\[
 \Wr(Dg,Dg_\zeta)=(E_{\rm a}-E_0)\Wr(g,g_\zeta)-E_{\rm a}'g\,Dg .
\]
Applying this identity twice gives the centered kernels
\begin{equation}\label{eq:centerkernels}
 \begin{aligned}
 Y_0&=g g_y/(2c)+\epsilon c(y/2+d),\\
 Y&=D_{\rm a}Y_0+\epsilon c\,g h,\qquad
 Z=E_{\rm a}Y+\epsilon c\,h\widehat h .
 \end{aligned}
\end{equation}
Evaluating at \(y=0\) gives \(\chi=g=1\), \(h=0\), and \(h_y=\widehat h=-D_{\rm a}\); using \(W=\chi Y\) and \(Y_y=\epsilon c h^2\), we find
\[
 W=\epsilon c d D_{\rm a},\qquad H=CE_{\rm a} W,\qquad
 W_y=0,\qquad W_{yy}=\nu^2 W,\qquad W_{yyy}=2\epsilon cD_{\rm a}^2.
\]
From \eqref{eq:kernels} and \(q_y=U-q^2\), we obtain for every \(d\ne0\):
\[
 q(0,d)=\frac{E_*}{C}+\frac{D_{\rm a}}{dE_{\rm a}},\qquad
 q_y(0,d)=C^2-2\nu^2-q(0,d)^2 .
\]
Setting \(d=d_c\) yields \(q=q_y=0\) and \(q_{yy}=U_y=-2W_{yyy}/W=2CE_{\rm a}>0\), while differentiating \(q(0,d)\) with respect to \(d\) gives \(q_d\) in \eqref{eq:critical}.

Next, since \(q_d(0,d_c)\ne0\), the implicit function theorem gives a local zero curve \(d=d(y)\) near \((0,d_c)\) with \(d'(0)=-q_y/q_d=0\) and \(d''(0)=-q_{yy}/q_d=8D_{\rm a}/C\), namely
\[
 d=d_c+\frac{4D_{\rm a}}{C}y^2+O(y^3).
\]
Its nondegenerate extremum produces the empty side, the double zero at \(d=d_c\), and the two simple zeros in \eqref{eq:split}.

Finally, to confirm that the source stays active at the fold, we evaluate \eqref{eq:Fminor} and \eqref{eq:centerkernels} at \(y=0\), obtaining \(F/W=\nu D_{\rm a}\) and \(\partial_y\log|F/W|=1/d\). At \((0,d_c)\), this gives \(b\ne0\) and \(b_y=b/d_c\); substituting both with \(q=0\) into \eqref{eq:firstcomponent} yields
\[
 a(0,d_c)=-\frac{2b(0,d_c)}{\lambda_*d_c},\qquad
 S_0=(ab)(0,d_c)=-\frac{2b(0,d_c)^2}{\lambda_*d_c}\ne0.
\]
Applying Theorem~\ref{thm:finite} with \(\ell=2\) and \(c_0=q_{yy}(0,d_c)/2=CE_{\rm a}\) then gives \eqref{eq:fluxpower}.
\end{proof}

\begin{figure}[!htbp]
\centering
\includegraphics[width=0.92\linewidth]{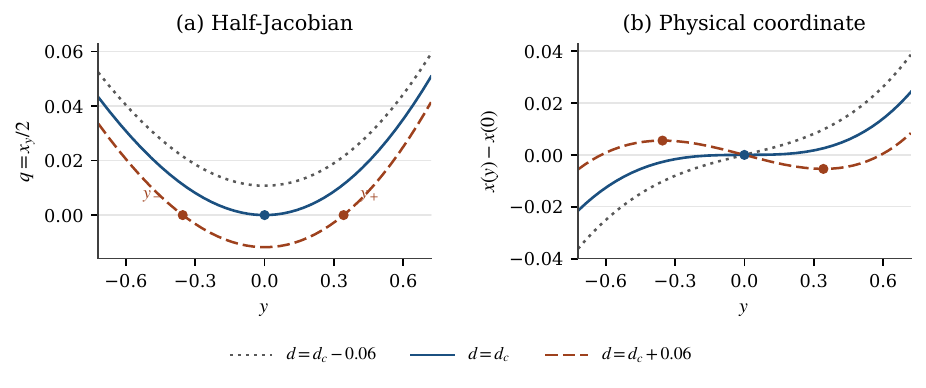}
\caption{Creation of two turning points in the hyperbolic family at \(\tau=0\), with \(k=1\), \(\nu=1/(2\sqrt2)\), \(c=1/4\), \(\alpha(\tau)=-\tau\), and \(d_c=-4/3\). The three line styles identify the same phases in both panels. The double zero of \(q\) in (a) gives a horizontal tangent without reversal in (b). At \(d=d_c+0.06\), the two simple zeros give a local maximum and minimum.}
\label{fig:fold}
\end{figure}

For example, we take \(k=1\), \(\nu=1/(2\sqrt2)\), \(c=1/4\), and \(\alpha(\tau)=-\tau\), which give \((d_c,S_0)=(-4/3,3/2)\) for the hyperbolic family and \((-12/5,5/6)\) for the trigonometric one. In Figure~\ref{fig:fold}, the critical map stays monotone through the origin and reverses direction twice after the split. At \(d=-4/3+0.06\), evaluating \eqref{eq:WHF} yields the two nearby zeros \(y_-\simeq-0.354244\) and \(y_+\simeq0.341786\), whereas the zeros of \(W\) and \(H\) lie farther out at \(y\simeq4.554038\) and \(6.671763\), producing the logarithmic ends of Theorem~\ref{thm:ends}.

\begin{figure}[!htbp]
\centering
\includegraphics[width=0.80\linewidth]{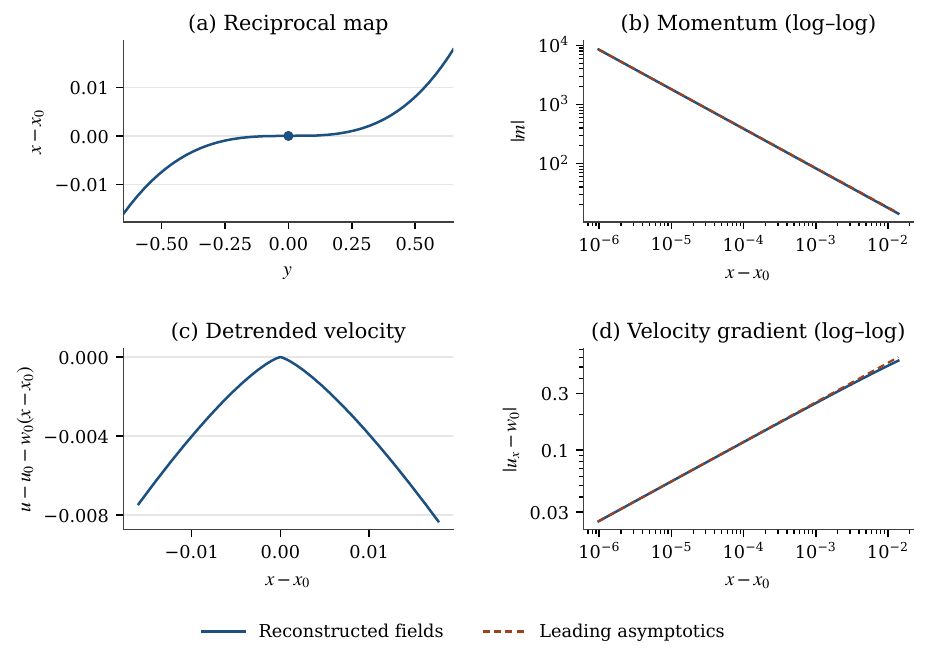}
\caption{Physical fields at the hyperbolic critical phase of Theorem~\ref{thm:fold}, with the parameters of Figure~\ref{fig:fold} and \(d=d_c\). The momentum diverges as \((x-x_0)^{-2/3}\), while the velocity gradient approaches \(w_0\) with exponent \(1/3\). Panels (b) and (d) use logarithmic axes on the right-hand branch, with the analytical prefactors from Theorem~\ref{thm:finite}.}
\label{fig:physical}
\end{figure}

The physical fields at the critical phase of Theorem~\ref{thm:fold} directly illustrate the regularity laws in Theorem~\ref{thm:finite}. Here \(x-x_0\sim (2CE_{\rm a}/3)y^3\), and integrating the asymptotic law for \(u_x-w_0\) gives
\[
 u-u_0-w_0(x-x_0)\sim-\frac34\left(\frac{3}{2CE_{\rm a}}\right)^{1/3}|x-x_0|^{4/3}.
\]
Figure~\ref{fig:physical} compares the reconstructed fields with these local laws; the two logarithmic plots use the right-hand branch, and no value of \(m\) is assigned at the singular point.

\subsection{Uniform bounds for hyperbolic coalescence}

At any fixed time, \(\Delta\) is real analytic and stays nonzero on both distant tails by Theorem~\ref{thm:ends}, so it can have only finitely many real zeros. Removing these zeros together with the principal zeros leaves a dense union of finitely many open intervals on each of which \(x\) is strictly monotone. Zeros are counted in the reciprocal variable \(y\); we note that different inverse branches may have overlapping images in \(x\), so all counts below are taken in \(y\).

\begin{theorem}[Uniform zero bound for the hyperbolic family]\label{thm:hyper}
For every admissible hyperbolic parameter choice and fixed time, \(\Delta\) has at most \(26\) real zeros counted with multiplicity (including any zero shared with \(W\) or \(H\), which contributes \(\ord\Delta=r_W+r_H-1=3\); we do not claim this bound is sharp). The regular set \(\{WH\Delta\ne0\}\) has at most \(29\) spatial components in \(y\), or at most \(25\) if \(W\) and \(H\) share a zero.
\end{theorem}
\begin{proof}
To bound the real zeros of \(\Delta\), we set \(\overline H=\e^{-Cy}H\) and expand both \(W\) and \(\overline H\) into exponentials. Whenever the two auxiliary columns share the same exponent \(\omega=\pm c\), subtracting the corresponding multiple of the ordinary column from its confluent partner removes the factor \(y\), since
\[
 \bigl(\D^j(y\e^{\omega y})-y\D^j\e^{\omega y}\bigr)\e^{-\omega y}=\partial_\omega(\omega^j).
\]
Opposite auxiliary exponents can leave at most a linear polynomial in \(y\). Thus \(W\), \(\overline H\), and their \(y\)-derivatives all lie in the span of
\[
 \e^{ay},\qquad y\e^{ay},\qquad \e^{(a+2c)y},\qquad \e^{(a-2c)y},
 \qquad a\in\{-\nu,\nu\},
\]
so every term has exponent \(a+2mc\) (\(m\in\{0,\pm1\}\)) and polynomial degree at most \(1-|m|\). Multiplying two such terms in \(\e^{-Cy}\Delta=W\overline H_y-W_y\overline H+CW\overline H\) produces exponents \((a_1+a_2)+2(m_1+m_2)c\) of degree at most \((1-|m_1|)+(1-|m_2|)\le 2-|m_1+m_2|\), giving
\[
 \e^{-Cy}\Delta\in
 \operatorname{span}\bigl\{y^j\e^{(a+2hc)y}:\,
 a\in\{0,\pm2\nu\},\; h\in\{0,\pm1,\pm2\},\; 0\le j\le 2-|h|\bigr\}.
\]

For distinct real rates \(\omega_i\), any nonzero exponential polynomial \(\sum_i R_i(y)\e^{\omega_i y}\) with \(\deg R_i\le d_i\) has at most \(\sum_i(d_i+1)-1\) real zeros counted with multiplicity \cite{karlin}. Dividing by \(\e^{\omega_1y}\), differentiating \(d_1+1\) times, and applying Rolle's theorem with multiplicities establishes this bound by induction on the number of rates; coinciding rates merge into a single polynomial without increasing the bound.

For each of the three choices of \(a\), there are \(3-|h|\) allowed powers of \(y\) at a given \(h\), so the count in Table~\ref{tab:dimcount} bounds the dimension of the span by \(3(1+2+3+2+1)=27\). By Theorem~\ref{thm:ends}, \(W(y)H(y)\ne0\) and \(q(y)\to C>0\) as \(|y|\to\infty\); since \(\Delta=WHq\) is nonzero on both tails, \(\Delta\not\equiv0\), and the bound above yields at most \(26\) real zeros.

Finally, removing two distinct principal zeros deletes at most two more points, leaving at most \(29\) intervals. If \(W\) and \(H\) share a zero, \eqref{eq:ends} gives \(\ord\Delta=r_W+r_H-1=3\), which accounts for \(3\) of the \(26\) zeros and leaves at most \(23\) additional zeros, yielding at most \(25\) intervals.
\end{proof}

\begin{table}[!htbp]
\centering
\caption{Dimension count for the exponential-polynomial space in Theorem~\ref{thm:hyper}. Each fixed \(a\in\{0,\pm2\nu\}\) contributes \(9\) basis functions, giving at most \(3\times 9=27\) in total; colliding rates merge into a single polynomial and only reduce this bound.}
\label{tab:dimcount}
\small
\begin{tabular}{@{}cccc@{}}
\toprule
\(|h|\) & Admissible \(h\) & Allowed \(j\) & Pairs \((h,j)\) \\
\midrule
0 & 1 & \(0,1,2\) & 3 \\
1 & 2 & \(0,1\) & 4 \\
2 & 2 & \(0\) & 2 \\
\midrule
\multicolumn{3}{r}{Total per \(a\) / Total for \(a\in\{0,\pm2\nu\}\)} & 9 / 27 \\
\bottomrule
\end{tabular}
\end{table}

\subsection{High-frequency trigonometric coalescence}

To see that this uniform bound breaks down once the auxiliary energy moves above \(C^2\), we now turn to the trigonometric family. Keeping \(k=1\), \(\nu=1/8\), \(\alpha(\tau)=-\tau\), and \(\tau=0\), we set \(\zeta=s>0\), \(c=s/2\), and \(\delta(s)=\pi/s\), which yields
\begin{equation}\label{eq:highseeds}
 \chi=\cosh(y/8),\qquad g=\cos(sy/2),\qquad
 g_s=-(y/2)\sin(sy/2),\qquad \lambda_*=\sqrt{15}/4 .
\end{equation}

\begin{theorem}[High-frequency turning points]\label{thm:high}
For the trigonometric family \eqref{eq:highseeds}, uniformly on every compact set \(K\subset(0,\infty)\),
\begin{equation}\label{eq:asym}
 q_s(y)=q_{\rm base}(y)+\frac{2\cos(sy)}{y}+O_K(s^{-1}),\qquad
 q_{\rm base}(y)=\frac12-\frac{\sech^2(y/8)/64}{1/2-\tfrac18\tanh(y/8)} .
\end{equation}
For all sufficiently large \(s\), the number of distinct Jacobian zeros in \(1<y<2\), away from \(WH=0\), is at least
\begin{equation}\label{eq:lower}
 \left\lfloor\frac{2s}{\pi}\right\rfloor-\left\lceil\frac{s}{\pi}\right\rceil .
\end{equation}
\end{theorem}
\begin{proof}
To locate the principal zeros first, we set \(d=0\) and \(\epsilon=-1\) in \eqref{eq:centerkernels}. Since \(h(0)=0\) and \(Y_0(0)=0\), we have \(Y(0)=Z(0)=0\), while \(h_y(0)=\widehat h(0)=-(c^2+\nu^2)\ne0\). This places the unique zeros of \(W\) and \(H\) at the origin with multiplicities \((3,1)\). From \eqref{eq:kernels}, we write
\[
 Y(y)=-c\int_0^y h^2\,\dd\eta,\qquad
 Z(y)=-c\int_0^y\widehat h^2\,\dd\eta .
\]
Because \(\sigma\), \(\vartheta\), and their derivatives are bounded independently of \(c\) on bounded \(y\)-intervals, we have \(h=-c\sin(cy)+O(1)\) and \(\widehat h=-c^2\cos(cy)+O(c)\). Integrating the squares and evaluating the derivatives separately gives
\begin{align*}
 Y&=-c^3y/2+O(c^2), & Y_y&=-c^3\sin^2(cy)+O(c^2),\\
 Z&=-c^5y/2+O(c^4), & Z_y&=-c^5\cos^2(cy)+O(c^4).
\end{align*}
Dividing on \(K\) (which is bounded away from zero) yields \(Y_y/Y=2\sin^2(cy)/y+O_K(c^{-1})\) and \(Z_y/Z=2\cos^2(cy)/y+O_K(c^{-1})\); substituting their difference into \eqref{eq:kernels} proves \eqref{eq:asym}.

To establish the lower bound \eqref{eq:lower}, we note that \(11/24\le q_{\rm base}<1/2\) and \(2/y\ge1\) on \([1,2]\). Choosing \(s\) large enough that the uniform error in \eqref{eq:asym} stays below \(1/4\), we find that consecutive grid points \(y_j=j\pi/s\in[1,2]\) alternate in sign for \(q_s\). By the intermediate value theorem, each open gap \((y_j,y_{j+1})\) contains a sign-changing zero, proving \eqref{eq:lower}. All such zeros avoid \(WH=0\) and correspond to finite-coordinate singularities by Theorem~\ref{thm:finite}.
\end{proof}

Theorems~\ref{thm:hyper} and \ref{thm:high} reveal a sharp qualitative distinction between the two confluent families: for hyperbolic energies below \(C^2\), the number of Jacobian zeros obeys a parameter-independent bound, whereas above \(C^2\) it can grow without bound even with the source energy held fixed.

\begin{figure}[!htbp]
\centering
\includegraphics[width=0.80\linewidth]{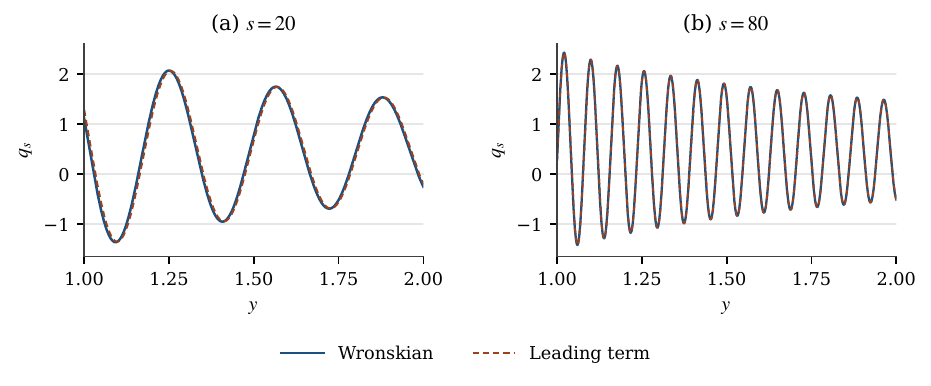}
\caption{Half-Jacobian \(q_s=x_y/2\) and the leading term \(q_{\rm base}+2\cos(sy)/y\) on the same reciprocal interval for two auxiliary frequencies. Both panels use \eqref{eq:highseeds}, with the same source point \(\lambda_*=\sqrt{15}/4\). The solid curve crosses zero more often as the frequency increases.}
\label{fig:high}
\end{figure}

At any fixed frequency, \eqref{eq:ends} gives \(q_s=-2/y+O(y)\) near the origin; the compact-set restriction in \eqref{eq:asym} keeps this logarithmic end outside the high-frequency expansion. Figure~\ref{fig:high} compares the exact Jacobian with its leading outer term where the expansion is uniform.

For a numerical check, we evaluated \(W\) and \(H\) directly from their defining determinants, replacing the last derivative row by the next row to obtain \(W_y\) and \(H_y\) (factoring \(\e^{Cy}\) out of the last column of \(H\) and \(H_y\) leaves their ratio unchanged). Table~\ref{tab:grids} reports the detected sign changes and sampled approximation errors on \([1,2]\). Because a grid sign count records only adjacent values of opposite sign, it may miss even-order zeros, whereas the rigorous lower bound in \eqref{eq:lower} is guaranteed by the analytic grid points used in the proof.

\begin{table}[!htbp]
\centering
\caption{Trigonometric family \eqref{eq:highseeds}. The sign-change counts agree on uniform grids of \(1601\) and \(3201\) points, and \(\mathcal E_s\) denotes the maximum of \(\lvert q_s-q_{\rm base}-2\cos(sy)/y\rvert\) over the finer grid.}
\label{tab:grids}
\small
\begin{tabular}{@{}lrrrr@{}}
\toprule
Auxiliary frequency \(s\) & 20 & 40 & 80 & 160\\
\midrule
Sign changes & 7 & 13 & 25 & 51\\
Maximum sampled error \(\mathcal E_s\) & 0.186156 & 0.093988 & 0.050471 & 0.024721\\
Scaled error \(s\mathcal E_s\) & 3.7231 & 3.7595 & 4.0377 & 3.9553\\
\bottomrule
\end{tabular}
\end{table}

\section{Discussion and outlook}\label{sec:end}

In this paper, we have clarified how an auxiliary Jordan chain shapes the physical coordinate of the sourced mCH equation through a quotient of two confluent Wronskians. While each determinant carries a monotone factor and vanishes only once at a logarithmic end, the logarithmic derivative of their quotient can change sign repeatedly at finite coordinates. In the trigonometric family, the difference of the two logarithmic derivatives in \eqref{eq:kernels} retains an order-one oscillation as the auxiliary frequency grows, creating arbitrarily many turning points on \(1<y<2\). By contrast, hyperbolic profiles stay inside a \(27\)-dimensional exponential-polynomial space at fixed time and have at most \(26\) real Jacobian zeros counted with multiplicity.

These explicit branches provide concrete test profiles for future weak-solution analysis. On each one-sided inverse branch, \(|m|\,|\dd x|=|\dd y|\) ensures that the momentum stays locally integrable near a finite Jacobian zero, and the source flux \(mS\) shares the same integrability threshold whenever \(S\) remains nonzero. At a fold, however, the reciprocal map is not globally one-to-one, so these branchwise estimates do not by themselves define a single-valued weak solution across the turning point; extending conservative or dissipative weak-solution frameworks \cite{bressan-conservative,bressan-dissipative} to the sourced system \eqref{eq:mch} requires additional matching conditions and a separate distributional analysis of the source term. Similarly, the phase fold in Theorem~\ref{thm:fold} shows explicitly how a degenerate coordinate map can coexist with an active source, and it points naturally toward a dynamical study of fold formation from smooth initial data.

This picture naturally leaves three questions for future work:
\begin{enumerate}
 \item Is the hyperbolic bound \(26\) in Theorem~\ref{thm:hyper} sharp once algebraic relations among the Wronskian coefficients are taken into account?
 \item Can a confluent branch be continued past a turning point as a single-valued weak solution of \eqref{eq:mch}?
 \item How do zero counts and fold bifurcations behave under higher-order confluence or multiple sources, and how do they connect to long-time soliton resolution \cite{yangtianli}?
\end{enumerate}

\section*{Declarations}

\noindent\textbf{Funding.}\quad This work is supported by the National Natural Science Foundation of China (NSFC) grants 12661050 and 11961049 and by the Key Project of Jiangxi Natural Science Foundation grant 20232ACB201004.

\smallskip\noindent\textbf{Conflict of interest.}\quad The authors declare that they have no conflict of interest.

\smallskip\noindent\textbf{Data availability.}\quad The numerical illustrations are evaluations of the formulas in this article. No external dataset was used.


\begin{thebibliography}{99}
\small
\setlength{\itemsep}{2pt}
\setlength{\parskip}{0pt}
\bibitem{bressan-conservative}
A. Bressan and A. Constantin,
Global conservative solutions of the Camassa--Holm equation,
\emph{Arch. Ration. Mech. Anal.} \textbf{183}(2) (2007), 215--239.
\doi{10.1007/s00205-006-0010-z}.
\bibitem{bressan-dissipative}
A. Bressan and A. Constantin,
Global dissipative solutions of the Camassa--Holm equation,
\emph{Anal. Appl.} \textbf{5}(1) (2007), 1--27.
\doi{10.1142/S0219530507000857}.
\bibitem{chvart}
O. Chvartatskyi, A. Dimakis, and F. M\"uller-Hoissen,
Self-consistent sources for integrable equations via deformations of binary Darboux transformations,
\emph{Lett. Math. Phys.} \textbf{106} (2016), 1139--1179.
\doi{10.1007/s11005-016-0859-1}.
\bibitem{crum}
M. M. Crum, Associated Sturm--Liouville systems,
\emph{Quart. J. Math. Oxford Ser. (2)} \textbf{6} (1955), 121--127.
\doi{10.1093/qmath/6.1.121}.
\bibitem{fernandez}
D. J. Fern\'andez C. and E. Salinas-Hern\'andez,
The confluent algorithm in second-order supersymmetric quantum mechanics,
\emph{J. Phys. A} \textbf{36} (2003), 2537--2543.
\doi{10.1088/0305-4470/36/10/313}.
\bibitem{huang}
Y. Huang, Y. Yao, and Y. Zeng,
On Camassa--Holm equation with self-consistent sources and its solutions,
\emph{Commun. Theor. Phys.} \textbf{53} (2010), 403--412.
\doi{10.1088/0253-6102/53/3/02}.
\bibitem{karlin}
S. Karlin and W. J. Studden,
\emph{Tchebycheff systems: With applications in analysis and statistics},
Interscience Publishers, New York, 1966.
\bibitem{karpenko}
I. Karpenko and D. Shepelsky, The modified Camassa--Holm equation on the half line: A Riemann--Hilbert approach,
\emph{Stud. Appl. Math.} \textbf{156} (2026), e70254.
\doi{10.1111/sapm.70254}.
\bibitem{liqz}
X. Li, C. Qu, and D.-J. Zhang,
The modified Camassa--Holm equation with self-consistent sources,
\emph{J. Phys. A} \textbf{58} (2025), 085202.
\doi{10.1088/1751-8121/adb549}.
\bibitem{matsuno}
Y. Matsuno, B\"acklund transformation and smooth multisoliton solutions for a modified Camassa--Holm equation with cubic nonlinearity,
\emph{J. Math. Phys.} \textbf{54} (2013), 051504.
\doi{10.1063/1.4807417}.
\bibitem{matveev}
V. B. Matveev, Generalized Wronskian formula for solutions of the KdV equations: first applications,
\emph{Phys. Lett. A} \textbf{166} (1992), 205--208.
\doi{10.1016/0375-9601(92)90362-P}.
\bibitem{olver}
P. J. Olver and P. Rosenau, Tri-Hamiltonian duality between solitons and solitary-wave solutions having compact support,
\emph{Phys. Rev. E} \textbf{53} (1996), 1900--1906.
\doi{10.1103/PhysRevE.53.1900}.
\bibitem{qiao}
Z. Qiao, A new integrable equation with cuspons and W/M-shape-peaks solitons,
\emph{J. Math. Phys.} \textbf{47} (2006), 112701.
\doi{10.1063/1.2365758}.
\bibitem{qiaofan}
Z. Qiao and E. Fan, Negative-order Korteweg--de Vries equations,
\emph{Phys. Rev. E} \textbf{86} (2012), 016601.
\doi{10.1103/PhysRevE.86.016601}.
\bibitem{rasinariu}
C. Rasinariu, U. Sukhatme, and A. Khare,
Negaton and positon solutions of the KdV and mKdV hierarchy,
\emph{J. Phys. A} \textbf{29} (1996), 1803--1823.
\doi{10.1088/0305-4470/29/8/027}.
\bibitem{xia}
B. Xia, R. Zhou, and Z. Qiao,
Darboux transformation and multi-soliton solutions of the Camassa--Holm equation and modified Camassa--Holm equation,
\emph{J. Math. Phys.} \textbf{57} (2016), 103502.
\doi{10.1063/1.4964256}.
\bibitem{yangtianli}
J.-J. Yang, S.-F. Tian, and Z.-Q. Li, The modified Camassa--Holm equation with nonzero background: Soliton resolution conjecture and asymptotic stability of $N$-soliton solutions,
\emph{Adv. Math.} \textbf{484} (2026), 110552.
\doi{10.1016/j.aim.2025.110552}.
\bibitem{zeng}
Y. Zeng, Y. Shao, and W. Xue,
Negaton and positon solutions of the soliton equation with self-consistent sources,
\emph{J. Phys. A} \textbf{36} (2003), 5035--5043.
\doi{10.1088/0305-4470/36/18/308}.
\end{thebibliography}
\end{document}